\documentclass[lettersize,journal]{IEEEtran}
\usepackage{cite}
\usepackage{amsmath,amssymb,amsfonts,amsthm}
\usepackage{mathtools}
\usepackage{graphicx}
\usepackage{textcomp}
\usepackage{subfigure}
\usepackage{url}
\usepackage{booktabs}
\usepackage{multirow}
\usepackage{color}
\usepackage{bm}
\usepackage{algorithm}
\usepackage{algpseudocode}
\usepackage{placeins}

\newtheorem{assmp}{\bf Assumption}
\newtheorem{pro}{\bf Problem}
\newtheorem{defin}{\bf Definition}
\newtheorem{rem}{\bf Remark}
\newtheorem{lem}{\bf Lemma}
\newtheorem{thm}{\bf Theorem}

\begin{document}

	\title{An Efficient Policy Iteration Method for Output Regulation via the Internal Model Principle}
	
	\author{Yuzhi~Zhu, Liquan~Lin, and~Jie~Huang, ~\IEEEmembership{Life Fellow,~IEEE}%
	\thanks{This work was supported in part by the Research Grants Council of the Hong Kong Special Administrative Region under grant No. 14203924.} 
	\thanks{The authors are with the Department of Mechanical and Automation Engineering, The Chinese University of Hong Kong, Shatin, N.T., Hong Kong, China.}}

	\maketitle
	
	\begin{abstract}
	The data-driven output regulation problem via the internal model principle has been studied by both policy-iteration and value-iteration methods within the integral reinforcement learning framework. Nevertheless, 
	this framework makes use of Kronecker products to derive vectorized data equations, which may lead to restrictive rank conditions and high computational cost.  
	Motivated by the Sylvester-transpose formulation for the continuous-time linear quadratic regulator problem, this paper proposes a Sylvester-transpose policy-iteration formulation for data-driven output regulation.
	Compared with the existing policy-iteration algorithm, the proposed formulation weakens the rank condition and improves computational efficiency.
	A numerical example is used to illustrate the advantages of the proposed approach.
	\end{abstract}
	

        \section{Introduction}
        
        The output regulation problem (ORP) simultaneously achieves asymptotic reference tracking and rejection of external disturbances, where both the reference inputs and disturbances are generated by an exosystem. It arises in a wide range of applications, including robotic trajectory tracking, spacecraft attitude control, active vibration isolation, and servo systems.   There are two classical model-based approaches for ORP, named the feedforward design approach and the internal model approach \cite{davision1976,fracncis1976,huang2004}. 
        The feedforward design approach makes use of the solution of the regulator equations to obtain the exact feedforward  control, which together with a stabilizing  feedback control {\color{black}achieves} output regulation.  
        On the other hand, the internal model approach {\color{black}transforms} the  ORP into a stabilization problem for an  augmented system, which consists of the given plant and a so-called internal model of the exosystem. The latter approach has an advantage in that it is insensitive to small variations of the parameters of the closed-loop system.

       Both of these model-based constructions rely on accurate knowledge of the plant nominal model, which can be difficult to obtain in practice due to modeling complexity, limited knowledge of system dynamics, and ubiquitous plant uncertainty. A natural approach is to first identify the unknown system from input-output data and then design the controller based on the identified model. However, the resulting controller may be sensitive to identification errors, and the additional identification step can also increase the computational and experimental burden. These limitations motivate the development of direct data-driven approaches that bypass explicit plant identification and synthesize controllers directly from measured data.
       Among direct data-driven control approaches, two major frameworks have received particular attention.  The first one is the adaptive dynamic programming (ADP) framework, also called integral reinforcement learning, which learns control policies or value functions from system trajectories {\cite{lewis2012,sutton2018reinforcement,bertsekas2019reinforcement}}. The second is the behavioral framework based on Willems et al.'s Fundamental Lemma \cite{willems2005,vanwaarde2020informativity,markovsky2021behavioral}, which characterizes system trajectories directly from measured data without requiring an explicit parametric model.
        For continuous-time (CT) systems,  ADP has led to a growing body of results ranging from stabilization to output regulation \cite{jiang2012computational,bian2016,vrabie2009adaptive,gao2016adaptive,lin2019pi,liu2018adaptive}, whereas the behavioral framework is still  relatively underdeveloped.

        Research on ADP for uncertain continuous-time linear systems was first developed for solving the linear quadratic regulator (LQR) problem. The policy iteration (PI) ADP method proposed in \cite{vrabie2009adaptive} pioneered this line of research by evaluating control policies along system trajectories without requiring knowledge of the drift dynamics or measurements of state derivatives, while still relying on partial knowledge of the input channel. Subsequently, \cite{jiang2012computational} formulated both policy evaluation and policy improvement using measured state--input data, thereby allowing both the system and input matrices to be unknown and enabling the same data set to be reused throughout the policy iteration process. A key limitation of PI, however, is that it requires an initially stabilizing feedback gain to initialize the iteration. To overcome this requirement, the value iteration (VI) ADP method was developed in \cite{bian2016}, eliminating the need for an initially stabilizing policy, albeit generally at the expense of additional iterations. 
        
        Subsequently, \cite{gao2016adaptive} extended the PI method to the ORP through a feedforward design. \cite{lintcns} further refined the algorithm in \cite{gao2016adaptive} by reducing its computational complexity and relaxing the associated solvability conditions. The VI method was later applied to the ORP in \cite{jiang2022value} within the feedforward design framework. However, these feedforward-based ADP methods require knowledge of the plant output equation and therefore cannot be directly applied to completely unknown linear systems. The internal model approach is then further developed to deal  with completely unknown linear systems.   \cite{liu2018adaptive} first developed a PI-based internal model approach for single-input single-output (SISO) systems. Then, \cite{lin2019pi} extended the PI-based internal model approach to the ORP for multi-input multi-output (MIMO) linear systems, while \cite{linhuang2025vi} further developed a VI-based internal model approach for MIMO systems.
        
        Nevertheless, existing ADP methods routinely make use of the Kronecker products of the measured data to derive a set of linear equations governing unknown variables, which results in high computational and memory costs as well as stringent data requirements. Recently, Lopez and M\"uller proposed a novel PI formulation for the LQR problem based on a Sylvester-transpose equation, thereby avoiding a fully vectorized Kronecker-product formulation \cite{lopez2023}. Their formulation substantially reduces the computational complexity and memory requirements and, importantly, also alleviates the amount of data required for policy evaluation.
        Motivated by this work, this paper develops a Sylvester-transpose PI formulation for data-driven output regulation. The main contributions are summarized as follows.
        \begin{enumerate}
        	\item A structured model-based Sylvester-transpose equation is developed for the augmented system, which leads to the iterative solution of the ORP by conventional model-based PI algorithm.
        	
	        \item A data-based Sylvester-transpose equation is formulated for solving the ORP via PI algorithm. It is shown that this formulation substantially  reduces the computational complexity,  and data requirements of existing ADP methods for the ORP.
        	
        	\item A refined implementation is further developed by eliminating unnecessary unknown variables of the policy iteration, thereby further reducing the computational cost of the proposed method.

        \end{enumerate}

		\indent \textbf{Notation} 
Throughout this paper, $\mathbb{R}$ and $ \mathbb{N}$  represent the sets of real numbers and nonnegative integers, respectively.
		$||\cdot||$ represents the Euclidean norm for vectors and the induced norm for matrices. For column vectors $a_i, i=1,\cdots,s$, $\operatorname{col}(a_1,\cdots,a_s)=[a_1^T,\cdots,a_s^T]^T$. For \(A\in\mathbb{R}^{n\times n}\), \(A^T\), \(\sigma(A)\), and \(\operatorname{rank}(A)\) denote its transpose, spectrum, and rank, respectively. For matrices \(A_i, i=1,\cdots,s\), \(\operatorname{blockdiag}\{A_1,\cdots,A_s\}\) denotes the block diagonal matrix with diagonal blocks \(A_1,\cdots,A_s\). \(I_n\) denotes the identity matrix of dimension \(n\). A square matrix is Hurwitz if all its eigenvalues have negative real parts.

        \section{Preliminaries} \label{sec:preliminaries}
        
        In this section,  we first summarize the model-based Sylvester-transpose formulation for the continuous-time LQR problem based on \cite{lopez2023}. Then, we review the model-based solution to the output regulation problem via the internal model principle \cite{huang2004}. 
        
        \subsection{Sylvester-transpose Formulation for Continuous-time LQR}\label{secsyllqr}
        Consider a continuous-time linear system in the following form:
        \begin{align}
        	\dot{x}=Ax+Bu,
        	\label{eq:lqr_system}
        \end{align}
        where \(x\in\mathbb{R}^{n}\) is the state and \(u\in\mathbb{R}^{m}\) is the input.
        The LQR problem for \eqref{eq:lqr_system} is to minimize the cost below:
        \begin{align}
        	J= \int_0^\infty (x^TQx+u^TRu)\,dt,
        	\label{eq:lqr_cost}
        \end{align}
        where \(Q=Q^T\geq0\), \(R=R^T>0\), and \((A,\sqrt{Q})\) is observable. 
        We assume the following. 
        	\begin{assmp}\label{ass1}
        	The pair $(A,B)$ is stabilizable.
        \end{assmp}
        Under Assumption \ref{ass1},    the algebraic Riccati equation
        \begin{align}
            A^TP^*+P^*A+Q-P^*BR^{-1}B^TP^*=0,
            \label{eq:lqr_are}
        \end{align}
        has a unique positive definite solution \(P^*>0\), and the optimal stabilizing feedback gain for minimizing $J$ is \(K^*=-R^{-1}B^TP^*\).
        As \eqref{eq:lqr_are} is nonlinear, an  approach for approximating \(P^*\) is given by iteratively solving the following linear Lyapunov equations \cite{Kleinman}:
        \begin{align}
            \begin{split}\label{eq:lqr_kleinman_eval}
            0={}&P_i(A+BK_i)
            +(A+BK_i)^TP_i\\
            &+Q+K_i^TRK_i,
            \end{split}
        \end{align}
        and updating $K_i$ with
        \begin{align}
            K_{i+1}=-R^{-1}B^TP_i,
            \label{eq:lqr_kleinman_improve}
        \end{align}
        where \(i=0,1,\cdots\), and \(K_0\) is such that \(A+BK_0\) is Hurwitz.
        \eqref{eq:lqr_kleinman_eval} and \eqref{eq:lqr_kleinman_improve} guarantee the following properties for \(i\in\mathbb{N}\):
        \begin{align*}
        &(1)\quad A+BK_i\ \textrm{is Hurwitz};\\
        &(2)\quad P^*\leq P_{i+1}\leq P_i;\\
        &(3)\quad \lim_{i\to\infty}K_i=K^*,\quad
        \lim_{i\to\infty}P_i=P^*.
        \end{align*}
        
        A key observation of \cite{lopez2023} is that \eqref{eq:lqr_kleinman_eval}--\eqref{eq:lqr_kleinman_improve} can be represented by a generalized Sylvester-transpose equation.  To show this, let
        \begin{align}
            \Theta_{i+1}
            =
            \begin{bmatrix}
                \Theta_{i+1}^1\\
                \Theta_{i+1}^2
            \end{bmatrix}
            \in\mathbb{R}^{(n+m)\times n},
            \label{eq:lqr_theta}
        \end{align}
        where \(\Theta_{i+1}^1\in\mathbb{R}^{n\times n}\) and \(\Theta_{i+1}^2\in\mathbb{R}^{m\times n}\) will recover \(P_i\) and \(K_{i+1}\), respectively. Define 
        \begin{align}
            \begin{split}\label{eq:lqr_sylvester_matrices}
            \mathcal{E}&=\begin{bmatrix}I_{n}&0\end{bmatrix},\\
            \Phi_i^+&=
            \begin{bmatrix}
                A+I_{n} & B\\
                -RK_i & R
            \end{bmatrix},\qquad
            \Phi_i^-=
            \begin{bmatrix}
                A-I_{n} & B\\
                -RK_i & R
            \end{bmatrix},\\
            \bar Q_i&=
            \begin{bmatrix}
                Q+K_i^TRK_i & 0\\
                0 & 0
            \end{bmatrix}.
            \end{split}
        \end{align}
        Then,
        the model-based Sylvester-transpose equation is
        \begin{align}
            (\Phi_i^-)^T\Theta_{i+1}\mathcal{E}
            +
            \mathcal{E}^T\Theta_{i+1}^T\Phi_i^+
            +
            \bar{Q}_{i}
            =
            0.
            \label{eq:lqr_model_sylvester}
        \end{align}
        The  following result was obtained in \cite{lopez2023}.
        
        \begin{thm}\label{thm:lqr_sylvester_equiv}
        Under Assumption \ref{ass1}, suppose  \(K_i\) is such that $A+BK_i$  {is Hurwitz}. Let \(P_i\) and \(K_{i+1}\) be generated by \eqref{eq:lqr_kleinman_eval}--\eqref{eq:lqr_kleinman_improve}. Then,
          \eqref{eq:lqr_model_sylvester} has a unique solution satisfying \(\Theta_{i+1}^1=P_i=(\Theta_{i+1}^1)^T\) and \(\Theta_{i+1}^2=K_{i+1}\). 
        \end{thm}
        
        \subsection{The Internal Model Approach to the Output Regulation Problem}

		Consider a class of continuous-time linear systems in the following form:
		\begin{align}
			\begin{split}\label{eq:plant}
				\dot{x}&=Ax+Bu+Ev\\
				y&=Cx+Du\\
				e&=Cx+Du+Fv
			\end{split}
		\end{align}
		where $x\in \mathbb{R}^n$, $u\in \mathbb{R}^m$ and $y\in \mathbb{R}^p$ are the state, control input and output of the system, respectively, and  $v\in \mathbb{R}^q$ is the exogenous signal  generated by the following  exosystem:
		\begin{align}\label{eq:exosystem}
			\dot{v}=Sv.
		\end{align}
		Let $y_0=-Fv$ be the reference output generated by the exosystem. Then, $e\in \mathbb{R}^p$ represents the tracking error of the system.

		The dynamic state feedback output regulation problem is defined as follows.
		\begin{pro}\label{p1}
			Given  plant \eqref{eq:plant} and exosystem \eqref{eq:exosystem},  design a dynamic state feedback controller $u$ of the following form
			\begin{align}
				\begin{split}\label{eq:controller}
					u=&K_xx+K_zz\\
					\dot{z}=&{G}_1z+{G}_2e
				\end{split}
			\end{align}
			with $z\in \mathbb{R}^{n_z}$ for some positive integer $n_z$
			such that the closed-loop system is exponentially stable with $v$ set to zero and $\lim\limits_{t\to \infty}e(t)=0$.
		\end{pro}
		
		The solvability of Problem \ref{p1} needs the following assumptions.

		\begin{assmp}\label{ass2}
			$S$ has no eigenvalues with negative real parts.
		\end{assmp}
		
		\begin{assmp}\label{ass3}
			For all $\lambda \in \sigma(S)$, $\textup{rank}(\begin{bmatrix}
				A-\lambda I & B\\C & D
			\end{bmatrix})=n+p$.
		\end{assmp}

		\begin{rem}
        Assumption \ref{ass2} is the standard non-decaying exosystem assumption in output regulation; even if it is not satisfied, the stable modes of the exosystem can be separated from the non-decaying modes and treated as decaying transients. Assumption \ref{ass3} is the regulator solvability condition, which excludes invariant zeros of the plant at the eigenvalues of the exosystem. These assumptions, together with the minimum \(p\)-copy internal model below, reduce the ORP to the stabilization of an augmented system.
        \end{rem}

		The concept of minimum \(p\)-copy internal model is given as follows.
		\begin{defin}\label{def:pcopy}
			A pair of matrices \((G_1,G_2)\) is said to be a minimum \(p\)-copy internal model of \(S\) if
			\[
			\begin{aligned}
			G_1&=\operatorname{blockdiag}\{\underbrace{\beta,\ldots,\beta}_{p\text{-tuple}}\},\\
			G_2&=\operatorname{blockdiag}\{\underbrace{\sigma,\ldots,\sigma}_{p\text{-tuple}}\},
			\end{aligned}
			\]
			where \(\beta\) is a constant square matrix whose characteristic polynomial equals the minimal polynomial of \(S\), and \(\sigma\) is a constant column vector such that \((\beta,\sigma)\) is controllable.
		\end{defin}

		Let \((G_1,G_2)\) be a minimum \(p\)-copy internal model of \(S\). We call the following system the augmented system.
		\begin{align}
			\begin{split}\label{eq:augmented_system}
				\dot{x}&=Ax+Bu+Ev\\
				\dot{z}&={G}_1z+{G}_2e\\
				e&=Cx+Du+Fv
			\end{split}
		\end{align}
Let \(\xi=\operatorname{col}(x,z)\in\mathbb{R}^r\), where \(r=n+n_z\), and define
		\begin{align}
		\begin{split}\label{eq:Y_J}
		Y&=\begin{bmatrix}
			A&0\\ {G}_2C&{G}_1
		\end{bmatrix}\in\mathbb{R}^{r\times r}\\
		J&=\begin{bmatrix}
			B\\ {G}_2D
		\end{bmatrix}\in\mathbb{R}^{r\times m}.
		\end{split}
		\end{align}
		Then the state equation of \eqref{eq:augmented_system} can be written as
		\begin{align}\label{eq:augmented_compact}
			\dot{\xi}=Y\xi+Ju+\begin{bmatrix}E\\G_2F\end{bmatrix}v.
		\end{align}
		
		Let \(K=[K_x,K_z]\in\mathbb{R}^{m\times r}\). 
		By Lemma 1.26 and Remark 1.28 in \cite{huang2004}, the solvability of Problem \ref{p1} is summarized as follows.
		
		\begin{thm} \label{thm1}
			Under Assumptions \ref{ass1}-\ref{ass3}, let \((G_1,G_2)\) be a minimum \(p\)-copy internal model of \(S\). Then, the pair $(Y,J)$ is stabilizable.
			Let  $K$ be such that $Y+JK$ is Hurwitz. Then Problem \ref{p1} is solved by the dynamic state feedback controller \eqref{eq:controller}.
		\end{thm}

		Since, by Theorem \ref{thm1}, \((Y,J)\) is stabilizable, the following algebraic Riccati equation (ARE)
		\begin{align}\label{riccati}
			Y^TP^*+P^*Y+Q-P^*JR^{-1}J^TP^*=0,
		\end{align}
        where \(Q=Q^T\geq0\), \(R=R^T>0\), with \((Y,\sqrt Q)\) observable, has a unique positive definite solution \(P^*\), and the optimal stabilizing feedback gain is given by
        \begin{align}
            K^*=-R^{-1}J^TP^*.
            \label{eq:orp_opt_gain}
        \end{align}
        Based on the Kleinman's algorithm \eqref{eq:lqr_kleinman_eval}-\eqref{eq:lqr_kleinman_improve}, an iterative approach for approximating \(P^*\) of \eqref{riccati} is to solve the following linear Lyapunov equation:
        \begin{align}
            0=(Y+JK_i)^TP_i+P_i(Y+JK_i)+Q+K_i^TRK_i
            \label{eq:orp_pi_eval}
        \end{align}
        and update
        \begin{align}
            K_{i+1}=-R^{-1}J^TP_i.
            \label{eq:orp_pi_improve}
        \end{align}
        where \(i=0,1,\cdots\), and \(K_0\) is such that \(Y+JK_0\) is Hurwitz. Equations \eqref{eq:orp_pi_eval} and \eqref{eq:orp_pi_improve} guarantee the following properties for \(i\in\mathbb{N}\):
        \begin{align*}
        &(1)\quad Y+JK_i\ \textrm{is Hurwitz};\\
        &(2)\quad P^*\leq P_{i+1}\leq P_i;\\
        &(3)\quad \lim_{i\to\infty}K_i=K^*,\quad
        \lim_{i\to\infty}P_i=P^*.
        \end{align*}

        \section{Data-Driven Sylvester-Transpose Formulation for ORP}
        \label{sec:formulation}
        
        In this section, we extend the Sylvester-transpose formulation intorduced in Section \ref{secsyllqr} to the output regulation problem for \eqref{eq:plant}, enabling an iterative solution of the Riccati equation \eqref{riccati}. We further establish a data-based equivalent formulation of the proposed Sylvester-transpose approach, which allows the resulting policy iteration to be implemented without explicit knowledge of the system model.

        \subsection{Model-Based Sylvester-Transpose Formulation for ORP}
        
        In this subsection, we first introduce a model-based Sylvester-transpose equation whose solution is equivalent to the model-based PI iterative equations \eqref{eq:orp_pi_eval}-\eqref{eq:orp_pi_improve} for ORP. 
        
        Before that, inspired by the data-driven ORP framework in \cite{linhuang2025vi}, we use a modified learning state \(\hat z\) instead of the controller state \(z\). Specifically, define
        \begin{align}
        	\begin{split}\label{eq:learning_compensator}
        		\dot{\hat z}&=G_1\hat z+G_2y,\\
        		\hat{\xi}&=\operatorname{col}(x,\hat z)\in\mathbb{R}^r,
        	\end{split}
        \end{align}
        where \(r=n+n_z\). Since \(y=Cx+Du\), the dynamics of \(\hat \xi\) can be written as
        \begin{align}
        	\begin{split}\label{eq:learning_dynamics}
        		\dot{\hat{\xi}}&=Y\hat{\xi}+Ju+\hat Ev,
        	\end{split}
        \end{align}
        where $\hat E=
        \begin{bmatrix}
        	E\\
        	0
        \end{bmatrix}.$
        Here \(Y\) and \(J\) are the same  as those defined in \eqref{eq:Y_J}, while \(\hat E\in\mathbb{R}^{r\times q}\) represents the exogenous channel in the learning dynamics.

        Let
        \(\Omega_{i+1}^{1}\in\mathbb{R}^{r\times r}\),
        \(\Omega_{i+1}^{2}\in\mathbb{R}^{m\times r}\), and
        \(\Omega_{i+1}^{3}\in\mathbb{R}^{q\times r}\)
        be unknown blocks. 
        Define the extended unknown matrix as
        \begin{align}
            \Omega_{i+1}
            =
            \begin{bmatrix}
                \Omega_{i+1}^{1}\\
                \Omega_{i+1}^{2}\\
                \Omega_{i+1}^{3}
            \end{bmatrix}
            \in\mathbb{R}^{(r+m+q)\times r},
            \label{eq:Omega_def}
        \end{align}
        And define a selection matrix as follows:
        \begin{align}
            \hat{\mathcal E}=
            \begin{bmatrix}
                I_r & 0 & 0
            \end{bmatrix}
            \in\mathbb{R}^{r\times(r+m+q)}.
            \label{eq:E3_def}
        \end{align}
        Next, let
        \begin{align}
        \begin{split}\label{eq:Psi_pm_def}
            \Psi_i^+
            &=
            \begin{bmatrix}
                Y+I_r & J & \hat E\\
                -RK_i & R & 0\\
                0 & 0 & -I_q
            \end{bmatrix},\\
            \Psi_i^-
            &=
            \begin{bmatrix}
                Y-I_r & J & \hat E\\
                -RK_i & R & 0\\
                0 & 0 & -I_q
            \end{bmatrix},
        \end{split}
        \end{align} 
       and let 
        \begin{align}
            \hat Q_i
            =
            \begin{bmatrix}
                Q+K_i^TRK_i & 0 & 0\\
                0 & 0 & 0\\
                0 & 0 & 0
            \end{bmatrix}
            \in\mathbb{R}^{(r+m+q)\times(r+m+q)}.
            \label{eq:Qhat_def}
        \end{align}
        
        \begin{rem}
        	The two matrices \(\Psi_i^+\) and \(\Psi_i^-\) differ only in the \(+I_r\) and \(-I_r\) shifts. As in \cite{lopez2023}, these shifts will make the first block $\Omega_{i+1}^1$ of $\Omega_{i+1}$ a symmetric matrix. 
        \end{rem}
        
         With these definitions, consider the matrix equation
        \begin{align}
            (\Psi_i^-)^T\Omega_{i+1}\hat{\mathcal E}
            +
            \hat{\mathcal E}^T\Omega_{i+1}^T\Psi_i^+
            +
            \hat Q_i
            =
            0.
            \label{eq:model_implicit_sylvester}
        \end{align}
        Then, we have the following result: 
        
        \begin{lem}\label{lem:model_implicit_equiv}
        Under Assumptions \ref{ass1}-\ref{ass3}, let \(K_i\) be such that $Y+JK_i$ is Hurwitz, \(P_i\) and  \(K_{i+1}\) be the solution of 
         \eqref{eq:orp_pi_eval}-\eqref{eq:orp_pi_improve}.  Then  \eqref{eq:model_implicit_sylvester} is equivalent to the following equations:
        \begin{align}
        \begin{split}\label{eq:model_equiv_list}
        \Omega_{i+1}^{1}&=(\Omega_{i+1}^{1})^T,\\
        0&=(Y+JK_i)^T\Omega_{i+1}^{1}
        +\Omega_{i+1}^{1}(Y+JK_i)\\
        &\quad+Q+K_i^TRK_i,\\
        \Omega_{i+1}^{2}&=-R^{-1}J^T\Omega_{i+1}^{1},\\
        \Omega_{i+1}^{3}&=\hat E^T\Omega_{i+1}^{1},
        \end{split}
        \end{align}
        and has a unique solution satisfying  \(\Omega_{i+1}^{1} = P_i \), \(\Omega_{i+1}^{2} = K_{i+1}\), and \(\Omega_{i+1}^{3}=\hat E^TP_i\).
        \end{lem}
        \begin{proof}
         
        Substituting \eqref{eq:Omega_def}, \eqref{eq:E3_def}, \eqref{eq:Psi_pm_def}, and \eqref{eq:Qhat_def} into \eqref{eq:model_implicit_sylvester} gives 
        \begin{align}
        \label{eq:model_block_expansion}
        0
        &=
        (\Psi_i^-)^T\Omega_{i+1}\hat{\mathcal E}
        +\hat{\mathcal E}^T\Omega_{i+1}^T\Psi_i^+
        +\hat Q_i\notag\\
        &=\resizebox{0.86\columnwidth}{!}{$
        \left[
        \begin{array}{ccc}
        \scriptstyle \Xi_i &
        \scriptstyle (\Omega_{i+1}^{1})^TJ+(\Omega_{i+1}^{2})^TR &
        \scriptstyle (\Omega_{i+1}^{1})^T\hat E-(\Omega_{i+1}^{3})^T\\
        \scriptstyle J^T\Omega_{i+1}^{1}+R\Omega_{i+1}^{2} & 0 & 0\\
        \scriptstyle \hat E^T\Omega_{i+1}^{1}-\Omega_{i+1}^{3} & 0 & 0
        \end{array}
        \right]$},
        \end{align}
        where the \((1,1)\)-block is
        \begin{align}
        \begin{split}\label{eq:Xi_block_def}
        \Xi_i
        &=(Y-I_r)^T\Omega_{i+1}^{1}
        -K_i^TR\Omega_{i+1}^{2}\\
        &\quad+(\Omega_{i+1}^{1})^T(Y+I_r)
        -(\Omega_{i+1}^{2})^TRK_i\\
        &\quad+Q+K_i^TRK_i.
        \end{split}
        \end{align}
        Since the matrix on the left hand side of \eqref{eq:model_block_expansion} is zero, each block must be zero. In particular, the \((2,1)\)- and \((3,1)\)-blocks give
        \begin{align}
        \begin{split}\label{eq:block_relations_K_L}
            J^T\Omega_{i+1}^{1}+R\Omega_{i+1}^{2}&=0,\\
            \hat E^T\Omega_{i+1}^{1}-\Omega_{i+1}^{3}&=0.
        \end{split}
        \end{align}
        Therefore,
        \begin{align}
        \begin{split}\label{eq:K_L_relations}
            \Omega_{i+1}^{2}&=-R^{-1}J^T\Omega_{i+1}^{1},\\
            \Omega_{i+1}^{3}&=\hat E^T\Omega_{i+1}^{1}.
        \end{split}
        \end{align}
        The first equation in \eqref{eq:K_L_relations} can be viewed as a policy-improvement step.


 It remains to show the first two relationships in \eqref{eq:model_equiv_list}. From \eqref{eq:Xi_block_def}, we have 
 \begin{align}
 	\begin{split}\label{eq:Xi_block2}
 		\Omega_{i+1}^{1}-(\Omega_{i+1}^{1})^T
 		&=Y^T\Omega_{i+1}^{1}
 		-K_i^TR\Omega_{i+1}^{2}\\
 		&\quad+(\Omega_{i+1}^{1})^TY
 		-(\Omega_{i+1}^{2})^TRK_i\\
 		&\quad+Q+K_i^TRK_i.
 	\end{split}
 \end{align}
 Since the right-hand side of \eqref{eq:Xi_block2} is symmetric, $\Omega_{i+1}^{1}-(\Omega_{i+1}^{1})^T$ must be symmetric for \eqref{eq:Xi_block2} to hold. Thus, $\Omega_{i+1}^{1}=(\Omega_{i+1}^{1})^T$ and 
 \begin{align}
 	\begin{split}\label{eq:Xi_block3}
 		0
 		&=Y^T\Omega_{i+1}^{1}
 		-K_i^TR\Omega_{i+1}^{2}+\Omega_{i+1}^{1}Y
 		-(\Omega_{i+1}^{2})^TRK_i\\
 		&\quad+Q+K_i^TRK_i.
 	\end{split}
 \end{align}
     Substituting \(\Omega_{i+1}^{2}=-R^{-1}J^T\Omega_{i+1}^{1}\) into \eqref{eq:Xi_block3} yields
        \begin{align}
        \begin{split}\label{eq:recover_model_pi}
            0
            &=
            (Y+JK_i)^T\Omega_{i+1}^{1}
            +
            \Omega_{i+1}^{1}(Y+JK_i)
            +
            Q+K_i^TRK_i.
        \end{split}
        \end{align}
        In conclusion, \eqref{eq:model_implicit_sylvester} implies \eqref{eq:model_equiv_list}.

        Conversely, suppose that the equations in \eqref{eq:model_equiv_list} hold. Then the \((2,1)\)- and \((3,1)\)-blocks of the right hand side of \eqref{eq:model_block_expansion} are zero, the symmetry of \(\Omega_{i+1}^{1}\) makes the shifted terms cancel, and the \((1,1)\)-block becomes the second equation in \eqref{eq:model_equiv_list}. Hence \eqref{eq:model_implicit_sylvester} holds. This proves the equivalence.
        
        On the other hand, since $K_i$ is stabilizing, $Y+JK_i$ is Hurwitz. Thus, the Sylvester equation $0=(Y+JK_i)^T\Gamma
        +\Gamma(Y+JK_i)+Q+K_i^TRK_i$ has a unique solution $\Gamma$. Consequently, $\Gamma=\Omega_{i+1}^{1}=P_i$, $\Omega_{i+1}^{2}=-R^{-1}J^T\Omega_{i+1}^{1}=K_{i+1}$, and $\Omega_{i+1}^{3}=\hat E^TP_i$.
        \end{proof}
        
        \subsection{Data-Driven Sylvester-Transpose Formulation for ORP}
        
        Like in \cite{lopez2023}, collect the data  over \(N_d\) time intervals
        \[
        [t_0,t_1],\ [t_1,t_2],\ \ldots,\ [t_{N_d-1},t_{N_d}].
        \]
        and, for each interval, define the integral data matrices
        \begin{align}
        \begin{split}\label{eq:data_matrices}
            X&=
            \left[
            \int_{t_0}^{t_1}\hat{\xi}(\tau)d\tau,\,
            \int_{t_1}^{t_2}\hat{\xi}(\tau)d\tau,\,
            \cdots,\,
            \int_{t_{N_d-1}}^{t_{N_d}}\hat{\xi}(\tau)d\tau
            \right]\\
            U&=
            \left[
            \int_{t_0}^{t_1}u(\tau)d\tau,\,
            \int_{t_1}^{t_2}u(\tau)d\tau,\,
            \cdots,\,
            \int_{t_{N_d-1}}^{t_{N_d}}u(\tau)d\tau
            \right]\\
            V&=
            \left[
            \int_{t_0}^{t_1}v(\tau)d\tau,\,
            \int_{t_1}^{t_2}v(\tau)d\tau,\,
            \cdots,\,
            \int_{t_{N_d-1}}^{t_{N_d}}v(\tau)d\tau
            \right].
        \end{split}
        \end{align}
        Thus,
        \[
        X\in\mathbb{R}^{r\times N_d},
        \qquad
        U\in\mathbb{R}^{m\times N_d},
        \qquad
        V\in\mathbb{R}^{q\times N_d}.
        \]
        The corresponding state increment matrix is defined by
        \begin{align}
        \begin{split}\label{eq:delta_x_data}
            \Delta X
            &=\resizebox{0.84\columnwidth}{!}{$
            \left[
            \hat{\xi}(t_1)-\hat{\xi}(t_0),\,
            \hat{\xi}(t_2)-\hat{\xi}(t_1),\,
            \cdots,\,
            \hat{\xi}(t_{N_d})-\hat{\xi}(t_{N_d-1})
            \right]$}.
        \end{split}
        \end{align}
        Integrating \eqref{eq:learning_dynamics} over each data interval gives the basic data identity
        \begin{align}
            \Delta X=YX+JU+\hat EV.
            \label{eq:data_identity_orp}
        \end{align}
        This identity is the starting point of the proposed data-driven formulation. It replaces the unknown model matrices in the learning dynamics by directly measured integral data.
        
        We now convert \eqref{eq:model_implicit_sylvester} into a data-based Sylvester-transpose equation. Define the stacked data matrix
        \begin{align}
            W=
            \begin{bmatrix}
                X\\
                U\\
                V
            \end{bmatrix}
            \in\mathbb{R}^{(r+m+q)\times N_d}.
            \label{eq:W_def}
        \end{align}
        The following assumption states the data requirement to be used by the proposed data-based Sylvester-transpose equation.
        \begin{assmp}\label{ass:data_rank}
        The collected data satisfy
        \begin{align}
            \operatorname{rank}(W)
            =
            \operatorname{rank}
            \begin{bmatrix}
                X\\
                U\\
                V
            \end{bmatrix}
            =
            r+m+q.
            \label{eq:proposed_rank_condition}
        \end{align}
        \end{assmp}
        This condition requires \(N_d\ge r+m+q\) and means that \(W\) has full row rank. 
        
        To obtain a data equation, left- and right-multiplying \eqref{eq:model_implicit_sylvester} by \(W^T\) and \(W\) gives
        \begin{align}
        \begin{split}\label{eq:projected_model_equation}
            0
            &=
            W^T
            \left[
            (\Psi_i^-)^T\Omega_{i+1}\hat{\mathcal E}
            +
            \hat{\mathcal E}^T\Omega_{i+1}^T\Psi_i^+
            +
            \hat Q_i
            \right]
            W.
        \end{split}
        \end{align}
        Then, using the data identity \eqref{eq:data_identity_orp}, the products \(\Psi_i^+W\) and \(\Psi_i^-W\) can be acquired without knowing \(Y\), \(J\), or \(\hat E\). Indeed, notice
        \begin{align}
        \begin{split}\label{eq:data_H_pm}
            \hat H_i^+
            &:=
            \Psi_i^+W
            =
            \begin{bmatrix}
                \Delta X+X\\
                -RK_iX+RU\\
                -V
            \end{bmatrix},\\
            \hat H_i^-
            &:=
            \Psi_i^-W
            =
            \begin{bmatrix}
                \Delta X-X\\
                -RK_iX+RU\\
                -V
            \end{bmatrix}, 
        \end{split}
        \end{align}
        and
        \begin{align}
            \hat{\mathcal E}W=X.
            \label{eq:E3W_data}
        \end{align}
        Substituting \eqref{eq:data_H_pm} and \eqref{eq:E3W_data} into \eqref{eq:projected_model_equation} gives the data-based Sylvester-transpose equation as follows:
        \begin{align}
        \begin{split}\label{eq:data_implicit_sylvester}
            0
            &=
            (\hat H_i^-)^T
            \Omega_{i+1}
            X
            +
            X^T
            \Omega_{i+1}^T
            \hat H_i^+
            \\
            &\quad
            +
            X^T
            (Q+K_i^TRK_i)
            X.
        \end{split}
        \end{align}
        All matrices in \eqref{eq:data_implicit_sylvester} are constructed from data and known design matrices. Thus, \eqref{eq:data_implicit_sylvester} has the property as summarized by the following theorem.
        
        \begin{thm}\label{thm:data_model_equivalence}
        Under Assumptions \ref{ass1} to \ref{ass:data_rank}, let \(K_i\) be  such that $Y+JK_i$ is Hurwitz.  Then the data-based Sylvester-transpose equation \eqref{eq:data_implicit_sylvester} has a unique solution that is equal  to the unique solution to \eqref{eq:model_implicit_sylvester}. 
        \end{thm}
        
        \begin{proof}
        By \eqref{eq:data_H_pm} and \eqref{eq:E3W_data}, \eqref{eq:data_implicit_sylvester} is  the same as equation \eqref{eq:projected_model_equation} written with measured data. Let
        \[
        M_i(\Omega_{i+1})
        =
        (\Psi_i^-)^T\Omega_{i+1}\hat{\mathcal E}
        +
        \hat{\mathcal E}^T\Omega_{i+1}^T\Psi_i^+
        +
        \hat Q_i.
        \]
        Then, \eqref{eq:model_implicit_sylvester} is $ M_i(\Omega_{i+1})=0$, and \eqref{eq:data_implicit_sylvester} is \(W^TM_i(\Omega_{i+1})W=0\). Obviously, \eqref{eq:model_implicit_sylvester} implies  \eqref{eq:data_implicit_sylvester}.
        
        Conversely, since \eqref{eq:proposed_rank_condition} holds, \(W\) has full row rank. Hence it has a right inverse \(W^\dagger\) satisfying \(WW^\dagger=I_{r+m+q}\). Therefore,
        \[
        M_i(\Omega_{i+1})
        =
        (W^\dagger)^T
        \bigl(W^TM_i(\Omega_{i+1})W\bigr)
        W^\dagger,
        \]
        and \eqref{eq:data_implicit_sylvester} holds implies \eqref{eq:model_implicit_sylvester} holds. 
        
        As a result, \eqref{eq:data_implicit_sylvester} is equivalent to \eqref{eq:model_implicit_sylvester}. 
        Hence, by Lemma \ref{lem:model_implicit_equiv}, the data equation \eqref{eq:data_implicit_sylvester} recovers the same PI update as the model-based PI equations \eqref{eq:orp_pi_eval}--\eqref{eq:orp_pi_improve}.
        \end{proof}

        \begin{rem}
        Assumption \ref{ass:data_rank} is a data-richness condition in the same spirit as persistency-of-excitation requirements in data-driven control \cite{willems2005}.  In practice, it is enforced by applying an exploration signal, such as \(u=K_0\hat{\xi}+\delta(t)\), and then checking the rank of \(W=\operatorname{col}(X,U,V)\) directly. If \eqref{eq:proposed_rank_condition} is not satisfied, more data windows or a richer exploration signal are required.
        \end{rem}

        \begin{rem}
        	 Compared with the method in \cite{lin2019pi}, our proposed data-driven method for the ORP requires substantially less data, owing to the significantly reduced dimension of the data matrix involved in the rank condition. Consequently, the required rank condition can be satisfied using data collected over a much shorter time interval. Moreover, the resulting reduction in the length of the data stack substantially decreases the computational burden of the proposed method.
        \end{rem}

        For comparison, in the  example of Section~\ref{sec:application} with \(n=8\), \(m=4\), \(p=2\), \(q=2\), \(n_z=pq=4\), and \(r=n+n_z=12\), the data-rank requirements of the two algorithms are summarized in Table~\ref{tab:rank_comparison}.
        \begin{table}[H]
        \centering
        \caption{Comparison of data-rank requirements for the example with \(n=8\), \(m=4\), \(p=2\), \(q=2\), and \(r=12\).}
        \label{tab:rank_comparison}
        \scriptsize
        \setlength{\tabcolsep}{2.5pt}
        \setlength{\arrayrulewidth}{0.4pt}
        \renewcommand{\arraystretch}{1.12}
        \begin{tabular}{|p{0.34\columnwidth}|p{0.48\columnwidth}|}
        \hline
        Method & Data-rank requirement\\
        \hline
        Algorithm in \cite{lin2019pi} & \(\frac{r(r+1)}{2}+rm+nq=142\).\\
        \hline
        Proposed method & \(r+m+q=18\).\\
        \hline
        \end{tabular}
        \end{table}
		
		The proposed data-driven solution to ORP is summarized in Algorithm \ref{alg:implicit_sylvester_orp}.
        \begin{algorithm}[H]
            \color{black}
            \caption{Sylvester-Transpose PI Algorithm for ORP}
            \label{alg:implicit_sylvester_orp}
            \begin{algorithmic}[1]
                \State Choose an initially stabilizing gain \(K_0\) such that \(Y+JK_0\) is Hurwitz.
                \State Apply \(u^0=K_0\hat{\xi}+\delta(t)\) with some exploring signal $\delta(t)$ and collect data until \eqref{eq:proposed_rank_condition} holds.
                \State Set \(i\leftarrow0\).
                \Repeat
                    \State Construct \(\hat H_i^+\) and \(\hat H_i^-\) from \eqref{eq:data_H_pm}.
                    \State {Solve \eqref{eq:data_implicit_sylvester} for \(\Omega_{i+1}\) by the iterative method in \cite{hajarian2016}.}
                    \State $P_i\leftarrow\Omega_{i+1}^1, K_{i+1}\leftarrow\Omega_{i+1}^2$.
                    \State Set \(i\leftarrow i+1\).
                \Until{\(\|P_i-P_{i-1}\| \leq \varepsilon \) with a prescribed tolerance $\varepsilon>0$.}
                \State  \(K=[K_x,K_z] \leftarrow K_i\), and implement \(u=K_xx+K_zz\), \(\dot z=G_1z+G_2e\).
            \end{algorithmic}
        \end{algorithm}
        
        \begin{rem}\color{black}
        	Although Algorithm~\ref{alg:implicit_sylvester_orp} requires an initial stabilizing control gain, such a gain can be readily obtained under the rank condition~\eqref{eq:proposed_rank_condition} using an approach similar to that in~\cite[Section IV-B]{lopez2023}.
        \end{rem}

        \subsection{A Refined Sylvester-Transpose PI Algorithm for ORP}
        \label{sec:refinement}
        

        Inspired by \cite{lin2019pi}, the PI Algorithm \ref{alg:implicit_sylvester_orp} can be further refined. Specifically, solving \eqref{eq:data_implicit_sylvester} once at \(i=0\) gives
        \begin{align}
        \Omega_{1}=
        \begin{bmatrix}
        \Omega_{1}^{1}\\
        \Omega_{1}^{2}\\
        \Omega_{1}^{3}
        \end{bmatrix}.
        \label{eq:first_full_solution}
        \end{align}
        By Lemma \ref{lem:model_implicit_equiv}, the three blocks satisfy
        \(\Omega_{1}^{1}=P_0\), \(\Omega_{1}^{2}=K_1=-R^{-1}J^TP_0\), and
        \(\Omega_{1}^{3}=\hat E^TP_0\). Since \(P_0\) is positive definite, we can obtain $J$ and $\hat{E}$ as follows:
        \begin{align}
        \begin{split}\label{eq:one_time_channel_computation}
        J
        &=
        -(\Omega_{1}^{1})^{-T}(\Omega_{1}^{2})^TR,\\
        \hat E
        &=
        (\Omega_{1}^{1})^{-T}(\Omega_{1}^{3})^T .
        \end{split}
        \end{align}
        Using these matrices, the second and third block rows of \(\Omega_{i+1}\) can be written as functions of the first block row:
        \begin{align}
        \begin{split}\label{eq:refined_block_substitution}
        \Omega_{i+1}
        =
        \begin{bmatrix}
        I_r\\
        -R^{-1}J^{T}\\
        \hat E^{T}
        \end{bmatrix}
        \Omega_{i+1}^{1}.
        \end{split}
        \end{align}
        Substituting \eqref{eq:refined_block_substitution} into \eqref{eq:data_implicit_sylvester} gives the refined data equation
        \begin{align}
        \begin{split}\label{eq:refined_data_equation}
        0={}&(\hat H_i^-)^T
        \begin{bmatrix}
        I_r\\
        -R^{-1}J^{T}\\
        \hat E^{T}
        \end{bmatrix}
        \Omega_{i+1}^{1}X\\
        &+X^T(\Omega_{i+1}^{1})^T
        \begin{bmatrix}
        I_r,&-JR^{-1},&\hat E
        \end{bmatrix}
        \hat H_i^+\\
        &+X^T(Q+K_i^TRK_i)X .
        \end{split}
        \end{align}
        \begin{lem}\label{lem:refined_solvability}
        Under Assumptions \ref{ass1}-\ref{ass3}, 
        suppose that \(K_i\) is such that $Y+J K_i$ is Hurwitz and
        \(\operatorname{rank}(X)=r\). Then the refined data equation
        \eqref{eq:refined_data_equation} has the unique solution
        \(\Omega_{i+1}^{1}=P_i\), where \(P_i\) is the solution of the
        model-based policy-evaluation equation \eqref{eq:orp_pi_eval}.
        \end{lem}
        \begin{proof}
        Let \(A_i=Y+JK_i\) and
        \[
        L=
        \begin{bmatrix}
        I_r,&-JR^{-1},&\hat E
        \end{bmatrix}^{T}.
        \]
        From \eqref{eq:data_identity_orp} and \eqref{eq:data_H_pm},
        \[
        (\hat H_i^-)^TL=X^T(A_i-I_r)^T,
        \qquad
        L^T\hat H_i^+=(A_i+I_r)X.
        \]
        Hence, \eqref{eq:refined_data_equation} is equivalent to
        \[
        X^T\mathcal M_i(\Omega_{i+1}^{1})X=0,
        \]
        where
        \[
        \begin{split}
        \mathcal M_i(\Omega_{i+1}^{1})
        ={}&(A_i-I_r)^T\Omega_{i+1}^{1}\\
        &+(\Omega_{i+1}^{1})^T(A_i+I_r)
        +Q+K_i^TRK_i.
        \end{split}
        \]
        Since \(\operatorname{rank}(X)=r\), \(X\) has a right inverse
        \(X^\dagger\) satisfying \(XX^\dagger=I_r\). Therefore,
        \(X^T\mathcal M_i(\Omega_{i+1}^{1})X=0\) if and only if
        \(\mathcal M_i(\Omega_{i+1}^{1})=0\). Subtracting the transpose
        of the latter equation from itself gives
        \[
        2\bigl((\Omega_{i+1}^{1})^T-\Omega_{i+1}^{1}\bigr)=0,
        \]
        so \(\Omega_{i+1}^{1}=(\Omega_{i+1}^{1})^T\). The equation \(\mathcal M_i(\Omega_{i+1}^{1})=0\) then
        reduces to
        \[
        A_i^T\Omega_{i+1}^{1}
        +\Omega_{i+1}^{1}A_i
        +Q+K_i^TRK_i=0.
        \]
        Because \(A_i\) is Hurwitz, this Lyapunov equation has the unique
        solution \(\Omega_{i+1}^{1}=P_i\). 
        \end{proof}
        
        \begin{rem}
        	Assumption \ref{ass:data_rank} already implies
        	\(\operatorname{rank}(X)=r\), because the rows of \(X\) form a
        	subset of the linearly independent rows of
        	\(W=\operatorname{col}(X,U,V)\).
        	Thus, the refined PI iterations require neither an additional
        	data-richness assumption nor a new data collection.
        \end{rem}
        
        Thus, by solving $P_i$ from \eqref{eq:refined_data_equation}, one can update $K_{i+1} $ by \eqref{eq:orp_pi_improve} since $J$ is obtained from \eqref{eq:one_time_channel_computation} already.

        {Algorithm~\ref{alg:refined_implicit_sylvester_orp} summarizes the refined implementation. It reuses the data collected for Algorithm~\ref{alg:implicit_sylvester_orp}, uses the first full block solution to form the fixed coefficients required by the reduced data equation, and then solves \eqref{eq:refined_data_equation} for $P_i$ in the remaining PI iterations.}
        
         \begin{rem}
        	{By this refined scheme, the unknowns in the remaining PI loop are reduced from \(\Omega_{i+1}\in\mathbb{R}^{(r+m+q)\times r}\) to \(\Omega_{i+1}^{1}\in\mathbb{R}^{r\times r}\). In the numerical example of Section~\ref{sec:application}, Algorithms~\ref{alg:implicit_sylvester_orp} and \ref{alg:refined_implicit_sylvester_orp} require \(1.346\times10^{-2}\) s and \(3.676\times10^{-3}\) s on average, respectively. Thus, Algorithm~\ref{alg:refined_implicit_sylvester_orp} is about \(3.66\) times faster than Algorithm~\ref{alg:implicit_sylvester_orp}.}
        \end{rem}

        \begin{algorithm}[H]
            \caption{Refined Sylvester-Transpose PI Algorithm for ORP}
            \label{alg:refined_implicit_sylvester_orp}
            \begin{algorithmic}[1]
                \State Use the data collected for Algorithm~\ref{alg:implicit_sylvester_orp} and set \(i\leftarrow0\).
                \State Construct \(\hat H_0^+\) and \(\hat H_0^-\), and solve \eqref{eq:data_implicit_sylvester} once for \(\Omega_1\).
                \State Set \(P_0\leftarrow\Omega_1^1\), \(K_1\leftarrow\Omega_1^2\), and form the fixed coefficient matrices required by \eqref{eq:refined_data_equation} according to \eqref{eq:one_time_channel_computation}.
                \State Set \(i\leftarrow1\).
                \Repeat
                    \State Construct \(\hat H_i^+\) and \(\hat H_i^-\) from \eqref{eq:data_H_pm}.
                    \State Solve \eqref{eq:refined_data_equation} for \(P_i=\Omega_{i+1}^1\) by the iterative method in \cite{hajarian2016}.
                    \State Update \(K_{i+1}\leftarrow-R^{-1}J^TP_i\).
                    \State Set \(i\leftarrow i+1\).
                \Until{\(\|P_{i-1}-P_{i-2}\|\leq\varepsilon\) for a prescribed \(\varepsilon>0\).}
                \State Set \(K=[K_x,K_z]\leftarrow K_i\) and implement \(u=K_xx+K_zz\), \(\dot z=G_1z+G_2e\).
            \end{algorithmic}
        \end{algorithm}

%
		
        \section{An Application}
        \label{sec:application}
        
        In this section, we use a  MIMO numerical example to illustrate the proposed method and compare it with {\color{black}the PI Algorithm in \cite{lin2019pi}}. 
        The system is in the form of \eqref{eq:plant} with
        \[
        n=8,\qquad m=4,\qquad p=2,\qquad q=2.
        \]
        The plant matrices are given as follows:
        \[
        \resizebox{\columnwidth}{!}{$
        A=
        \begin{bmatrix}
        -1.00&1.00&0.08&0&0.02&0&0.03&0\\
        0&1.00&0&0.05&0&0.01&0&0.02\\
        0.02&0&-0.60&0.20&0.03&0&0.05&0\\
        0&0.03&-0.15&-0.90&0&0.04&0&0.05\\
        0&0&0.05&0&-0.70&0.25&0.04&0\\
        0.02&0&0&0.04&-0.20&-1.10&0&0.04\\
        0.01&0&0.04&0&0.05&0&-0.80&0.30\\
        0&0.02&0&0.04&0&0.06&-0.25&-1.20
        \end{bmatrix}.
        $}
        \]
        \[
        \resizebox{\columnwidth}{!}{$
        B=
        \begin{bmatrix}
        0&1.00&0.20&0\\
        1.00&0&0.10&0.20\\
        0.30&0.10&1.00&0.10\\
        0.10&0.20&0.50&1.00\\
        0.20&0&0.30&0.70\\
        0&0.30&0.20&0.60\\
        0.40&0.10&0.20&0.50\\
        0.10&0.35&0.30&0.40
        \end{bmatrix},\quad
        E=
        \begin{bmatrix}
        0&0\\
        0&1.50\\
        0.40&0\\
        0&0.30\\
        0.25&0.10\\
        0.10&0.35\\
        0.20&0.15\\
        0.05&0.25
        \end{bmatrix}.
        $}
        \]
        {\small
        \[
        C=
        \begin{bmatrix}
        1.00&0&0.20&0&0.10&0&0.05&0\\
        0&1.00&0&0.20&0&0.10&0&0.05
        \end{bmatrix},
        \]
        \[
        D=
        \begin{bmatrix}
        0&1.00&0.20&0.10\\
        0&0&0.30&0.20
        \end{bmatrix},\quad
        F=
        \begin{bmatrix}
        -1.00&0\\
        0&-2.00
        \end{bmatrix}.
        \]}
        The exosystem matrix and the minimum \(p\)-copy internal model are
        \[
        \resizebox{\columnwidth}{!}{$
        S=
        \begin{bmatrix}
        0&1\\
        -1&0
        \end{bmatrix},\quad
        G_1=I_2\otimes S=
        \begin{bmatrix}
        0&1&0&0\\
        -1&0&0&0\\
        0&0&0&1\\
        0&0&-1&0
        \end{bmatrix},\quad
        G_2=I_2\otimes
        \begin{bmatrix}0\\1\end{bmatrix}
        =
        \begin{bmatrix}
        0&0\\
        1&0\\
        0&0\\
        0&1
        \end{bmatrix}.
        $}
        \]
        Since \(p=2\) and \(q=2\), we have
        \[
        n_z=pq=4,\qquad r=n+n_z=12.
        \]
        The weighting matrices are chosen as
        \[
        Q=I_{12},\qquad R=I_4.
        \]
        The initially stabilizing gain \(K_0\) is given as follows:
        \begingroup\scriptsize
        \setlength{\arraycolsep}{2.2pt}
        \begin{align*}
        K_0&=\begin{bmatrix}K_{0,1}&K_{0,2}\end{bmatrix},\\
        K_{0,1}&=
        \begin{bmatrix}
        -0.0062&-1.9173&0.0041&-0.0577&0.0018&-0.0141\\
        -0.0616&-0.0227&-0.0135&0.0005&-0.0065&-0.0002\\
        -0.0181&-0.2356&-0.0087&-0.0125&-0.0033&-0.0045\\
        -0.0042&-0.4611&-0.0004&-0.0216&-0.0024&-0.0077
        \end{bmatrix},\\
        K_{0,2}&=
        \begin{bmatrix}
        0.0028&-0.0198&0.0088&-0.0013&0.0379&-0.0520\\
        -0.0038&-0.0005&0.0256&-0.0929&0.0067&0.0198\\
        -0.0019&-0.0041&0.0158&-0.0189&0.0063&-0.0463\\
        -0.0010&-0.0070&0.0038&-0.0040&0.0222&-0.0524
        \end{bmatrix},
        \end{align*}
        \endgroup

 During data collection, the input is chosen as
        \[
        u=K_0\hat{\xi}+\delta(t),
        \]
        where \(\delta(t)\in\mathbb{R}^4\) is a multi-sine exploration signal as follows:
        \[
        \delta(t)=1.10\sum_{\ell=1}^{10}\sin(f_\ell t+\theta_\ell).
        \]
        Here \(f_\ell\in\mathbb{R}^4\) and \(\theta_\ell\in\mathbb{R}^4\) are the \(\ell\)th columns of the frequency and phase matrices \(F_\delta=[f_1,\ldots,f_{10}]\) and \(\Theta_\delta=[\theta_1,\ldots,\theta_{10}]\), and \(\sin(\cdot)\) is applied elementwise. The matrices used in the simulation are
        \[
        \resizebox{\columnwidth}{!}{$
        F_\delta=
        \begin{bmatrix}
        0.9327&2.2348&3.5306&4.6283&5.9516&7.2113&8.4512&9.7619&10.943&12.238\\
        1.2448&2.5559&3.6880&5.0945&6.2864&7.5100&8.7286&9.9474&11.175&12.431\\
        1.4588&2.7203&4.0331&5.2440&6.5090&7.7098&9.0247&10.252&11.511&12.709\\
        1.7627&2.9998&4.2551&5.4051&6.7610&7.9378&9.2034&10.426&11.704&12.978
        \end{bmatrix}.
        $}
        \]
        \[
        \resizebox{\columnwidth}{!}{$
        \Theta_\delta=
        \begin{bmatrix}
        0.4371&5.4501&0.8372&1.1192&3.1160&5.4268&4.7686&6.0977&4.7708&2.4143\\
        2.0559&2.8911&3.4204&1.3660&5.0257&4.5659&5.3363&1.6809&3.8631&4.1014\\
        4.3911&2.8550&1.9221&5.1527&0.8775&2.5214&1.4527&3.7100&5.5686&2.0593\\
        1.0554&1.1262&5.3401&2.2941&2.3941&0.2589&3.9846&5.0528&5.6380&1.2237
        \end{bmatrix}.
        $}
        \]
        The initial conditions are
    \[
        	\resizebox{\columnwidth}{!}{$
        \begin{split}\label{eq:app_initial_conditions}
        x(0)&=[0.3554,-0.2156,-0.0659,
        -0.1226,0.0452,0.0119,
        0.0177,0.0188]^T,\\
        \hat z(0)&=[0,0,0,0]^T,\\
        v(0)&=[2,-1.5]^T.
        \end{split}$}
      \]
      
\begin{figure}[H]
        \centering
        \includegraphics[width=\columnwidth]{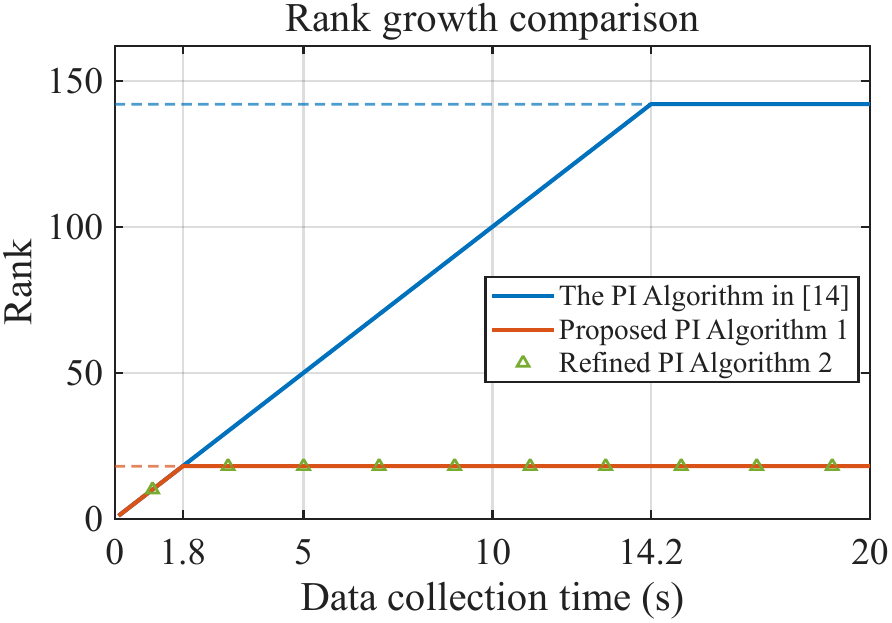}
        \caption{{Rank growth comparison.}}
        \label{fig:app_rank_growth}
        \end{figure}

        We first compare the data requirements {\color{black}among the PI Algorithm in \cite{lin2019pi}, the Proposed PI Algorithm~\ref{alg:implicit_sylvester_orp}, and the Refined PI Algorithm~\ref{alg:refined_implicit_sylvester_orp}}. The data over the intervals $\{[0,\delta t], [\delta t, 2\delta t], \cdots, [(N-1)\delta t, N\delta t]\}$ with $\delta t=0.10$ s, and $N=200$ {are} collected for illustration.
        Fig.~\ref{fig:app_rank_growth} shows the rank growth during data collection for {\color{black}the PI Algorithm in \cite{lin2019pi}, the Proposed PI Algorithm~\ref{alg:implicit_sylvester_orp}, and the Refined PI Algorithm~\ref{alg:refined_implicit_sylvester_orp}}. The lower rank condition in Table~\ref{tab:rank_comparison} is satisfied much earlier by {\color{black}the Proposed PI Algorithm~\ref{alg:implicit_sylvester_orp} and the Refined PI Algorithm~\ref{alg:refined_implicit_sylvester_orp}, at $t=1.8$~s, compared with $t=14.2$~s for the PI Algorithm in \cite{lin2019pi}}.

        \FloatBarrier
        
\begin{figure}[H]
        \centering
        \includegraphics[width=\columnwidth]{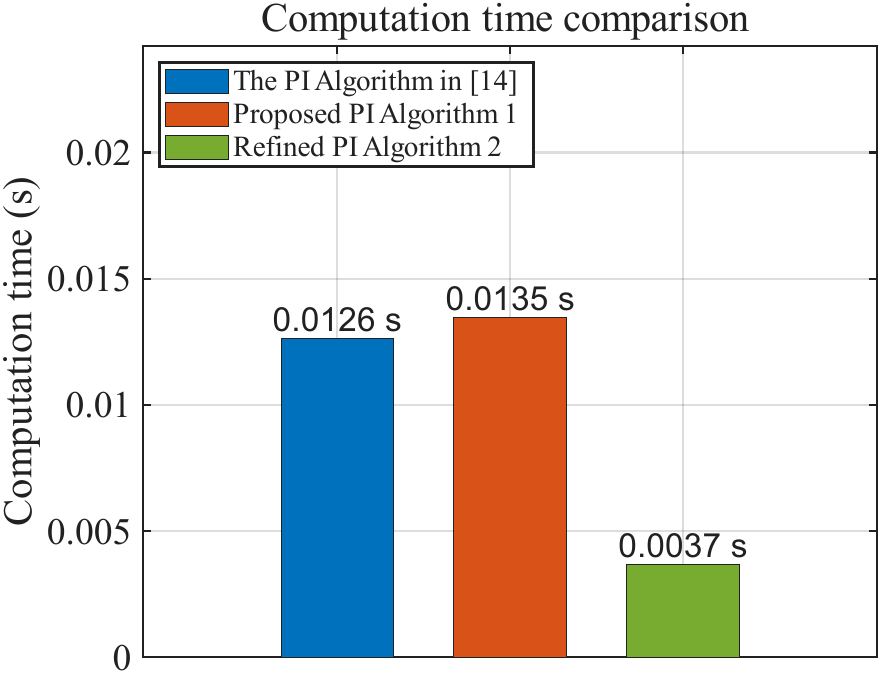}
        \caption{{\color{black}Computation time comparison.}}\label{fig:app_computation_time}
        \end{figure}

        {\color{black}We next compare the computation time of the three implementations. As shown in Fig.~\ref{fig:app_computation_time}, {\color{black}the PI Algorithm in \cite{lin2019pi} requires \(1.262\times10^{-2}\) s on average.} The average computation time of {\color{black}the Proposed PI Algorithm~\ref{alg:implicit_sylvester_orp}} is {\color{black}\(1.346\times10^{-2}\)} s, while {\color{black}the Refined PI Algorithm~\ref{alg:refined_implicit_sylvester_orp}} reduces it to {\color{black}\(3.676\times10^{-3}\)} s. {\color{black}For each algorithm, the reported computation time is the average over 10 repeated runs of the complete controller-learning procedure. Each timed run includes the required preprocessing and the PI loop, but excludes data collection.}}
        
        \FloatBarrier
        
\begin{figure}[H]
        \centering
        \includegraphics[width=\columnwidth]{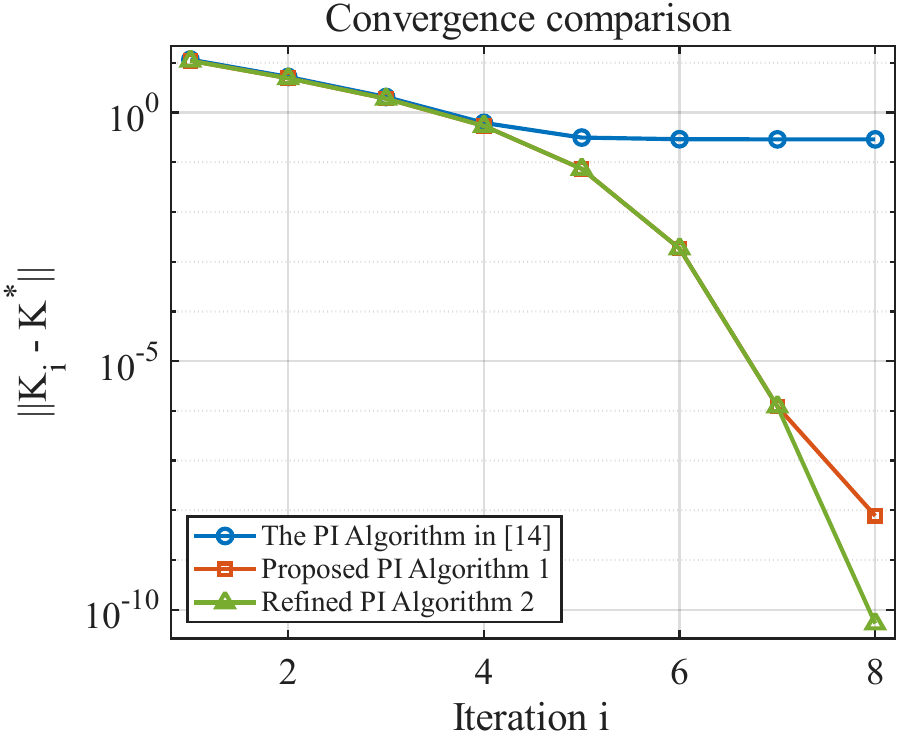}
        \caption{{\color{black}Convergence comparison.}}\label{fig:app_convergence}
        \end{figure}

        Fig.~\ref{fig:app_convergence} shows the convergence of the approximate feedback gain in comparison with the benchmark optimal gain \(K^*\).  After the same number of PI steps, {\color{black}the PI Algorithm in \cite{lin2019pi}, the Proposed PI Algorithm~\ref{alg:implicit_sylvester_orp}, and the Refined PI Algorithm~\ref{alg:refined_implicit_sylvester_orp}} all converge, while {\color{black}the Proposed PI Algorithm~\ref{alg:implicit_sylvester_orp} and the Refined PI Algorithm~\ref{alg:refined_implicit_sylvester_orp}} reach smaller gain errors.
        
        \FloatBarrier
        
\begin{figure}[H]
        \centering
        \includegraphics[width=\columnwidth]{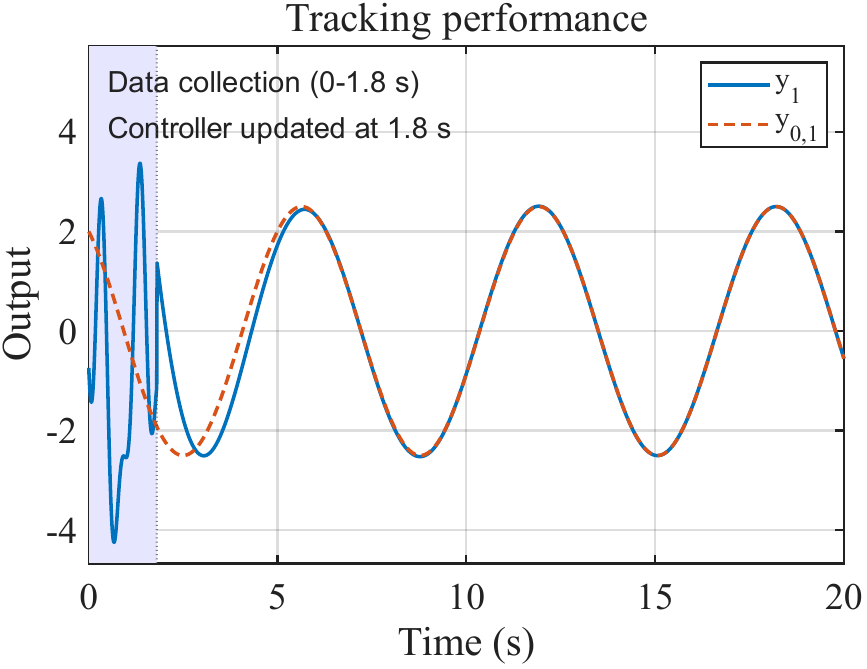}
        \caption{{\color{black}Tracking performance of the first output component using the Refined PI Algorithm~\ref{alg:refined_implicit_sylvester_orp}.}}\label{fig:app_tracking}
        \end{figure}

        Fig.~\ref{fig:app_tracking} shows the sinusoidal tracking performance for the first component of the two-dimensional regulated output. The shaded part corresponds to the data-collection stage, and the learned controller is inserted after the controller update. {\color{black}The controller used in this tracking simulation is learned by {\color{black}the Refined PI Algorithm~\ref{alg:refined_implicit_sylvester_orp}}.} It is noted that the learned controller works satisfactorily. 
        
        \FloatBarrier
        
        The numerical results demonstrate that the proposed method substantially reduces the required rank condition on the data. As a result, the rank condition is satisfied earlier during data collection, allowing the algorithm to operate with fewer data windows. {\color{black}The Refined PI Algorithm~\ref{alg:refined_implicit_sylvester_orp}} further reduces the computational time, while the tracking results demonstrate the effectiveness of the proposed approach in achieving accurate output regulation.

		\section{Conclusions}\label{sec5}
		
		This paper has proposed a Sylvester-transpose policy-iteration formulation for data-driven output regulation. Compared with the algorithm in \cite{lin2019pi}, the proposed method reduces the dimension of the data matrix required for the rank test from
		\[
		\frac{r(r+1)}{2}+rm+nq
		\]
		to
		\[
		r+m+q.
		\]
		Under this relaxed rank condition, the data-based Sylvester-transpose equation is equivalent to the corresponding model-based PI iteration. 
		Furthermore, a refined formulation is developed to further improve the computational efficiency of the proposed Sylvester-transpose PI method by eliminating unnecessary unknowns from the iteration. A numerical example demonstrates the reduced rank requirement, the computational savings achieved by the refined implementation, the convergence of the learned gain to the benchmark optimal gain, and the tracking performance. These results highlight the advantage of the proposed algorithm in improving the scalability of data-driven output regulation for high-dimensional systems.

\end{document}